\documentclass[12pt]{amsart}
\usepackage[left=2.90cm, right=2.90cm, top=3.30cm, bottom=3.30cm]{geometry}

\usepackage{amsfonts,graphics,amsmath,amsthm,amsfonts,amscd,amssymb,amsmath,latexsym,multicol,
 mathrsfs}
\usepackage{epsfig,url}
\usepackage{flafter}
\usepackage{fancyhdr}
\usepackage[hyperindex,breaklinks]{hyperref}
\hypersetup{colorlinks=true, linkcolor=black, breaklinks=true}

\usepackage{graphicx}
\usepackage{xcolor}
\usepackage{float}
\usepackage{bm}
\usepackage{enumitem}
\usepackage{multirow}
\usepackage{scalerel,stackengine}
\usepackage{stmaryrd}
\usepackage{datetime}
\usepackage[title]{appendix}
\usepackage{url}
\usepackage{tabulary}
\usepackage{booktabs}
\usepackage{tikz}
\usetikzlibrary{positioning}
\usepackage{verbatim}

\usepackage[utf8]{inputenc}
\usepackage[english]{babel}
\usepackage{csquotes}

\usepackage{comment}

\usepackage{CJKutf8}

\usepackage{quiver}

\theoremstyle{definition}
\newtheorem*{Rem}{Remark}
\newtheorem*{Pf}{Proof}
\newtheorem*{Ack}{Acknowledgement}

\newtheorem*{Dis}{Disclosure of AI use}

\theoremstyle{plain}
\newtheorem{Thm}{Theorem}[section]
\newtheorem{Lem}[Thm]{Lemma}

\newtheorem{Def}[Thm]{Definition}
\newtheorem{Prop}[Thm]{Proposition}
\newtheorem{Cor}[Thm]{Corollary}

\newtheorem{Conj}[Thm]{Conjecture}
\newtheorem{Ass}[Thm]{Assumption}

\newtheorem{theorema}{Theorem}

\title[\textbf{Cone conjecture and boundedness}]{\textbf{On the cone conjecture and boundedness of rationally connected pairs}}
\author{Fulin Xu}
\date{(Dated: \today)}
\begin{document}

\begin{abstract}
Assuming existence of good minimal models of dimension at most $d$, we prove that for a rationally connected $\mathbb{Q}$-factorial klt Calabi-Yau pair $(X,\Delta)$ of dimension $d$, the Morrison-Kawamata cone conjecture holds for $(X,\Delta)$. Moreover, the set of rationally connected klt Calabi-Yau pairs of fixed dimension and index forms a log bounded family. In particular, these results hold unconditionally up to dimension $3$. Recently, abundance conjecture is claimed to be proved by OpenAI. Assuming that result is correct, these results hold in every dimension. 
\end{abstract}

\maketitle

\tableofcontents

\section{Introduction}

Throughout this paper, we work over $\mathbb{C}$. 

We will often use the following assumption on existence of good minimal models. 

\begin{Ass}[Good minimal models for log canonical pairs in dimension $d$]\label{Ass main}
We say that Assumption \ref{Ass main} holds in dimension $d$ if for any projective lc pair $(X,B)$ of dimension $d$ with $\mathbb{R}$-boundary $B$ such that $K_X+B$ is pseudo-effective, $(X,B)$ admits a good minimal model. 
\end{Ass}

\begin{Rem}
The assumption is known in dimension at most 3 by the classical minimal model and abundance theorems. 

Recently, abundance conjecture is claimed to be proved by OpenAI \cite{OAI}. Assuming that result is correct, Assumption \ref{Ass main} holds in every dimension. We note that \cite[Theorem 11.1]{OAI} allows $\mathbb{R}$-coefficients. 
\end{Rem}

\subsection{Morrison-Kawamata cone conjecture}

Classification is one of the central problems in algebraic geometry. 
Minimal model program and abundance conjecture predict that every algebraic variety can be decomposed into three basic blocks, i.e. Fano varieties, Calabi-Yau varieties and general type varieties. 

To study these building blocks, we need to study all possible morphisms (resp. rational maps) starting from these varieties. This leads to the study of nef (resp. movable) cones. 

For Fano varieties, the cones are rational polyhedral by the cone theorem. 
For
varieties of general type, the cone can be far from rational polyhedral, while the birational
automorphism group is always finite. 

For Calabi-Yau varieties, the Morrison-Kawamata cone conjecture predicts that the effective nef cone admits a
rational polyhedral fundamental domain under the action of the automorphism group. This expectation would give a complete picture in this story. 

The first formulation of the cone conjecture is due to Morrison and Kawamata, see \cite{Mor96} and \cite{Kaw97}. 
We consider the following version of the cone conjecture, formulated by Totaro in \cite{Tot09}:

\begin{Conj}\label{Conj cone}
Let $(X/S,\Delta)$ be a projective klt Calabi-Yau pair, where $X$ is $\mathbb{Q}$-factorial with $\Delta$ an $\mathbb{R}$-boundary. Then 

(a) The number of ${\rm Aut}(X/S, \Delta)$-equivalence classes of faces of the cone $\mathcal{A}^e(X/S)$
corresponding to birational contractions or fiber space structures is finite. Moreover, the action of ${\rm Aut}(X/S,\Delta)$ on the effective nef cone $\mathcal{A}^e(X/S)$ admits a rational polyhedral fundamental domain $\Pi$, in the sense that: 

(1) $\mathcal{A}^e(X/S) = \bigcup_{g\in {\rm Aut}(X/S,\Delta)}g_*\Pi$, 

(2) $\text{Int }\Pi \cap g_*\text{Int }\Pi= \emptyset$ unless $g_* = 1$.

(b) The number of ${\rm PsAut}(X/S, \Delta)$-equivalence classes of chambers $\mathcal{A}^e
(X_0 /S)$
in the cone $\mathcal{M}^e
(X/S)$ corresponding to marked small $\mathbb{Q}$-factorial modifications $X_0 \to S$ of $X \to S$ is finite. Moreover, the action of ${\rm PsAut}(X/S,\Delta)$ on the effective movable cone $\mathcal{M}^e(X/S)$ admits a rational polyhedral fundamental domain $\Pi^\prime$, in the sense that: 

(1) $\mathcal{M}^e(X/S) = \bigcup_{g\in {\rm PsAut}(X/S,\Delta)}g_*\Pi^\prime$, 

(2) $\text{Int }\Pi^\prime \cap g_*\text{Int }\Pi^\prime= \emptyset$ unless $g_* = 1$. 

\end{Conj}

We briefly summarise some known results. 

When $S$ is a point, the cone conjecture is
known in dimension $2$ \cite{Ste85,Nam85,Kaw97,Tot09}, for abelian varieties \cite{PS12}, and for projective hyperk\"ahler manifolds \cite{Mar11}. For the general case in higher dimensions, we have some good partial results \cite{LP13, Ogu14, PS23,  MQ24, Xu24, GLSW24, Lut24, Gac25}, while the full cone conjecture still remains open even in dimension $3$. 

For the relative case, it is known in many cases that the cone conjecture for the geometric generic fiber implies the relative cone conjecture \cite{Kaw97, FHS21, LZ22, Li23, MS24, CLLZ25}. 

We recommend a good survey by Lazic–Oguiso–Peternell, see \cite{LOP18}. 

In this paper, we prove that under Assumption \ref{Ass main}, Conjecture \ref{Conj cone} holds for rationally connected klt Calabi-Yau pairs: 

\begin{Thm}\label{Thm main cone}
Assume Assumption \ref{Ass main} holds in dimension at most $d$. Let $(X,\Delta)$ be a rationally connected $\mathbb{Q}$-factorial klt Calabi-Yau pair of dimension $d$. 
Then the Morrison-Kawamata cone conjecture holds for $(X,\Delta)$. 
\end{Thm}

\subsection{Boundedness of rationally connected Calabi-Yau pairs}

In general, when we try to solve a classification problem, the first step is to find some suitable numerical invariant to ensure boundedness, and then try to understand the moduli space. Rationally connected varieties of fixed dimension are unbounded, so we need to impose further structures or conditions. 

One good choice is to consider rationally connected Calabi-Yau pairs. The geometry of rationally connected Calabi-Yau pairs is interesting since they have rich rational curves and numerically trivial canonical classes. On the other hand, they appear naturally as bases of elliptic Calabi-Yau manifolds. 

After the solution of the BAB conjecture \cite{Bir19, Bir21}, it becomes possible to consider boundedness of rationally connected klt Calabi-Yau pairs. For rationally connected klt Calabi-Yau pairs with fixed index, it is proved that they are bounded in codimension $1$ \cite{DCS21, BDCS20, HJ24}. Moreover, for rationally connected varieties with nef anti-canonical divisor and bounded singularities, it is proved that they are bounded in codimension $1$ \cite{Bir23}. 

It is expected that Morrison-Kawamata cone conjecture is a good way to pass from boundedness in codimension $1$ to full boundedness, see \cite{Bir23}. 

Using the connection with the Morrison-Kawamata cone conjecture, under Assumption \ref{Ass main}, we prove boundedness of rationally connected klt Calabi-Yau pairs with fixed index. 

\begin{Thm}\label{Thm main bounded}
Let $N,d$ be positive integers. Assume Assumption \ref{Ass main} holds in dimension at most $d$. 
Consider projective klt pairs $(X,B)$ where

$\bullet$ $X$ is rationally connected of dimension $d$, and

$\bullet$ $N(K_X +B) \sim 0$.

Then such pairs $(X,B)$ form a log bounded family. 
\end{Thm}

With \cite[Corollary 1.8]{Bir23}, we may state the above theorem in a more general way: 

\begin{Thm}\label{Thm main bounded2}
Let $d$ be a positive integer, and $\Phi \subset [0,1]$ be a DCC set of rational numbers. Assume Assumption \ref{Ass main} holds in dimension at most $d$. 
Consider projective klt pairs $(X,B)$ where

$\bullet$ $X$ is rationally connected of dimension $d$, 

$\bullet$ the coefficients of $B$ are in $\Phi$, and

$\bullet$ $K_X +B \sim_{\mathbb{Q}} 0$.

Then such pairs $(X,B)$ form a log bounded family. 
\end{Thm}

\subsection{Semiampleness conjecture for klt Calabi-Yau pairs}

The semiampleness conjecture for klt Calabi-Yau pairs predicts that any nef $\mathbb{Q}$-divisor on a klt Calabi-Yau pair is numerically semiample, see  \cite{LOP18, LP18, LOP20, LP20a, LP20b}. 

As a Corollary, we deduce semiampleness conjecture for rationally connected klt Calabi-Yau pairs under existence of good minimal models. 

\begin{Cor}\label{Cor nonvanishing}
Assume Assumption \ref{Ass main} holds in dimension at most $d$. Let $(X,\Delta)$ be a rationally connected $\mathbb{Q}$-factorial klt Calabi-Yau pair of dimension $d$. 
Then any nef $\mathbb{Q}$-divisor on $X$ is semiample. 
\end{Cor}

\begin{Rem}
We also note that the semiampleness conjecture, and more generally, the numerical semiampleness of nef adjoint divisors, is claimed to be solved by OpenAI \cite{OAI:Numerical-Semiampleness-of-Nef-Adjoint-Divisors-October-3-2026}, using very different arguments. 
\end{Rem}

\subsection{Description of the proof}

For any fixed dimension $d$, we proceed by induction on the Picard number $\rho(X)$: 

\begin{theorema}\label{Thm_A}
Assume Assumption \ref{Ass main} holds in dimension at most $d$. Let $(X,\Delta)$ be a rationally connected $\mathbb{Q}$-factorial klt Calabi-Yau pair in dimension $d$ such that $\Delta\neq 0$, and the Picard number $\rho(X)\leq n$. 

Then for any $v>0$, we have 

$\bullet$ the set of SQMs $X^\prime$ of $X$ such that $X^\prime$ admits $v$-marked $K_{X^\prime}$-negative divisorial contractions or Mori fiber spaces is finite; 

$\bullet$ for a fixed SQM $X^\prime$ of $X$, the set of $v$-marked $K_{X^\prime}$-negative divisorial contractions or Mori fiber spaces of  $X^\prime$ is finite up to ${ \rm Aut}(X^\prime,\Delta^\prime)$, where $\Delta^\prime$ is the strict transform of $\Delta$. 

In particular, for any $v>0$, the set of $v$-marked $K_{X^\prime}$-negative divisorial contractions or Mori fiber spaces of some SQM $X^\prime$ of $X$ is finite up to ${ \rm PsAut}(X,\Delta)$. 

Moreover, there exists some $v_0$ such that any $K_{X^\prime}$-negative divisorial contraction or Mori fiber space of some SQM $X^\prime$ of $X$ is $v_0$-marked. 
\end{theorema}

\begin{Rem}
We define $v$-marked $K_X$-negative divisorial contractions or Mori fiber spaces of SQMs as \cite{Xu25}, see Definition \ref{Def marked contraction}. 
\end{Rem}

\begin{theorema}\label{Thm_B}
Assume Assumption \ref{Ass main} holds in dimension at most $d$. Let $(X,\Delta)$ be a rationally connected $\mathbb{Q}$-factorial klt Calabi-Yau pair in dimension $d$ such that $\Delta\neq 0$, and the Picard number $\rho(X)\leq n$. 

Then the Morrison-Kawamata cone conjecture holds for $(X,\Delta)$. 
\end{theorema}

\begin{theorema}\label{Thm_C}
Let $N,n,d$ be positive integers. Assume Assumption \ref{Ass main} holds in dimension at most $d$. 
Consider projective klt pairs $(X,B)$ where

$\bullet$ $X$ is rationally connected of dimension $d$, and $B\neq 0$, 

$\bullet$ $N(K_X +B) \sim 0$, and

$\bullet$ $X$ admits a projective small $\mathbb{Q}$-factorialization
$X'\to X$ with $\rho(X^\prime)\leq n$.

Then such pairs $(X,B)$ form a log bounded family. 
\end{theorema}

The proof proceeds by induction on the dimension $d$, and for a fixed dimension $d$, we proceed by induction on the Picard number $n$. 

We first verify the initial cases. When $X$ has Picard number $1$, $X$ is the only SQM of itself, and $X$ admits no nontrivial divisorial contractions or Mori fiber spaces. So Theorem \ref{Thm_A}$_{d,1}$ holds trivially. 

Then we prove that:

$\bullet$ Theorem \ref{Thm_A}$_{d,n}$,  Theorem \ref{Thm_B}$_{d,n-1}$, and Theorem \ref{Thm main cone}$_{d^\prime}$, $d^\prime< d$ imply Theorem \ref{Thm_B}$_{d,n}$, see Lemma \ref{Lem1}. 

$\bullet$ Theorem \ref{Thm_B}$_{d,n}$ implies Theorem \ref{Thm_C}$_{d,n}$, see Lemma \ref{Lem2}.  

$\bullet$ Theorem \ref{Thm_C}$_{d,n}$ and  Theorem \ref{Thm main bounded}$_{d^\prime}$, $d^\prime< d$ imply Theorem \ref{Thm_A}$_{d,n+1}$, see Lemma \ref{Lem3}.

Then, for fixed dimension $d$, we remove the condition that $\Delta\neq 0$: 

$\bullet$ Theorem \ref{Thm_B}$_{d,n}$, $n\in \mathbb{N}_{>0}$ implies Theorem \ref{Thm main cone}$_{d}$, see Lemma \ref{Lem4}. 

$\bullet$ Theorem \ref{Thm_C}$_{d,n}$, $n\in \mathbb{N}_{>0}$ and Theorem \ref{Thm main cone}$_{d}$ imply Theorem \ref{Thm main bounded}$_{d}$, see Lemma \ref{Lem5}.

\begin{Ack}
The author would like to thank Professor Caucher Birkar for his constant support and guidance. He thanks Yixuan Fu, Xintong Jiang, Santai Qu, Haoran Zhu for useful discussions. 
\end{Ack}

\begin{Dis}
The main arguments of this paper were developed without any use of AI. After the first draft, AI is used to revise the paper, correct typos and mistakes, and improve the presentation. All the changes according to AI suggestions are done manually. 
\end{Dis}

\section{Preliminaries}

\subsection{Various cones in the N\'eron-Severi space}

In this section, we recall the definitions of various cones in the N\'eron-Severi space. Throughout this subsection, we work with a contraction $f \colon X \to Z$. When $Z$ is a point, we will often omit $f$ (or $Z$) from the notation.

We start with some standard definitions concerning divisors.

Let $f \colon X \to Z$ be a contraction of normal varieties, and let $D$ be a Cartier divisor on $X$. We say that $D$ is:
\begin{itemize}
\item[(a)] \emph{$f$-nef} if $(D \cdot C) \geq 0$ for every curve $C$ on $X$ contracted by $f$;

\item[(b)] \emph{$f$-movable} if
\[
\operatorname{codim} \operatorname{Supp} \operatorname{Coker}
\bigl(f^*f_*\mathcal{O}_X(D) \to \mathcal{O}_X(D)\bigr) \geq 2;
\]

\item[(c)] \emph{$f$-effective} if $f_*\mathcal{O}_X(D) \neq 0$; and

\item[(d)] \emph{$f$-big} if its restriction to the generic fiber of $f$ has maximal Kodaira dimension.
\end{itemize}

The N\'eron--Severi group
\[
NS(X/Z) = \{\text{Cartier divisors on } X\}/
(\text{numerical equivalence over } Z)
\]
is known to be finitely generated. We set
\[
N^1(X/Z) = NS(X/Z)\otimes_{\mathbb{Z}} \mathbb{R},
\]
which is called the N\'eron--Severi space. Its dimension
\[
\rho(X/Z) = \dim N^1(X/Z)
\]
is called the relative Picard number. For an $\mathbb{R}$-Cartier divisor $D$, we denote its numerical class in $N^1(X/Z)$ by $[D]$.

We now introduce several cones in $N^1(X/Z)$.

\begin{Def}
Let $f \colon X \to Z$ be a contraction of normal varieties. We define the following cones in $N^1(X/Z)$:
\begin{itemize}
\item[(a)] The \emph{$f$-nef cone}, denoted by $\bar{\mathcal{A}}(X/Z)$, is the closed convex cone generated by the numerical classes of $f$-nef divisors.

\item[(b)] The \emph{closed $f$-movable cone}, denoted by $\bar{\mathcal{M}}(X/Z)$, is the closure of the convex cone generated by the numerical classes of $f$-movable divisors.

\item[(c)] The \emph{$f$-pseudo-effective cone}, denoted by $\bar{\mathcal{B}}(X/Z)$, is the closure of the convex cone generated by the numerical classes of $f$-effective divisors.
\end{itemize}
\end{Def}

We denote by $\mathcal{A}(X/Z) \subseteq \bar{\mathcal{A}}(X/Z)$ (resp. $\mathcal{B}(X/Z) \subseteq \bar{\mathcal{B}}(X/Z)$) the open convex cone generated by the numerical classes of $f$-ample (resp. $f$-big) divisors. These are called the \emph{$f$-ample cone} and the \emph{$f$-big cone}, respectively. We also denote by $\mathcal{M}(X/Z) \subseteq \bar{\mathcal{M}}(X/Z)$ the convex cone generated by the numerical classes of $f$-movable divisors.

Finally, we denote by $\mathcal{B}^e(X/Z)$ the \emph{$f$-effective cone}, namely, the convex cone generated by the numerical classes of $f$-effective Cartier divisors. We further define
\[
\mathcal{A}^e(X/Z) :=
\bar{\mathcal{A}}(X/Z) \cap \mathcal{B}^e(X/Z)
\]
and
\[
\mathcal{M}^e(X/Z) :=
\bar{\mathcal{M}}(X/Z) \cap \mathcal{B}^e(X/Z).
\]
These are called the \emph{$f$-effective $f$-nef cone} and the \emph{$f$-effective $f$-movable cone}, respectively.

\subsection{Relative minimal model program}

\begin{Prop}
\label{Prop relative MMP}
Let $(X,\Delta)$ be a projective klt pair, and $f:X\to Y$ be a projective morphism of projective varieties. 

Let $H_Y$ be a very ample divisor on $Y$ and $H_X \sim nf^*H_Y$ be an effective divisor such that $(X,\Delta+H_X)$ is klt and $n>2\dim X$. Then any $K_X+\Delta+H_X$-MMP on $X$ is a $K_X+\Delta$-MMP on $X$ over $Y$. 

Moreover, if $K_X+\Delta+H_X$ is semiample, then the semiample fibration $X \to Z$ is a semiample fibration of $K_X+\Delta$ over $Y$. 
\end{Prop}

\begin{Pf}
It suffices to show that any $K_X+\Delta+H_X$-non-positive extremal ray is contracted by $f$, i.e. for any $K_X+\Delta+H_X$-non-positive extremal ray $R$ on $X$, we have $R\cdot H_X = 0$. 

Suppose the contrary, let $C$ be a rational curve generating $R$. Then we have $C\cdot H_X>0$, then $C\cdot H_X = f_*C\cdot nH_Y >2\dim X$. By cone theorem, $(K_X+\Delta)\cdot C \geq -2\dim X$. So $(K_X+\Delta+H_X)\cdot C >0$, which leads to a contradiction. 

\hfill
\qedsymbol
\end{Pf}

\subsection{Boundedness of Fano type fibrations}

First we recall some standard notation about boundedness. 

A collection $V$ of projective varieties is said to be \emph{bounded} (resp. \emph{bounded
in codimension one}) if there exists a projective morphism $h: \mathcal{X} \to {S}$ between schemes of finite
type such that each $X\in V$ is isomorphic (resp. isomorphic in codimension one) to $\mathcal{X}_s$ for some
closed point $s \in S$. 

A collection $V$ of projective log pairs is said to be \emph{log bounded} if there is a projective morphism
$h: \mathcal{X} \to {S}$ between schemes of finite type and a reduced divisor $\mathcal{E}$ on $\mathcal{X}$ where $\mathcal{E}$ does not contain
any fiber of $h$, such that for every $(X,B) \in V$, there is a closed point $s \in S$ and an isomorphism
$f : \mathcal{X}_s \to X$ such that $\mathcal{E}_s := \mathcal{E}|_{\mathcal{X}_s} $
coincides with the support of $f^{-1}_* B$. Note that in practice we often apply \cite[Proposition 2.10]{BDCS20} to get a stronger statement.

\begin{Def}(\cite[Definition 1.1]{Bir24}, \cite[Definition 2.6]{HJ24})
Let $d,r$ be natural numbers and $\epsilon$ be a positive real number. A
$(d, r, \epsilon)$-Fano type (log Calabi-Yau) fibration consists of a pair $(X,B)$ and a base polarized contraction $f : X \to (Z,A)$ such that we have the following:

$\bullet$ $(X,B)$ is a projective $\epsilon$-lc pair of dimension $d$,

$\bullet$ $K_X +B\sim_{\mathbb{R}}f^*L$ for some $\mathbb{R}$-divisor $L$,

$\bullet$ $-K_X$ is big over $Z$, i.e. $X$ is of Fano type over $Z$,

$\bullet$ $A$ is a very ample divisor on $Z$ with $A^{\dim Z} \leq r$, and

$\bullet$ $A-L$ is ample.

\end{Def}

\begin{Thm}(\cite[Theorem 2.3]{Bir24}, \cite[Theorem 3.1]{HJ24})\label{Thm bdd of fano type}
Let $d,r$ be natural numbers and $\epsilon,\delta$ be positive real numbers. 
Consider
the set of all $(d,r,\epsilon)$-Fano type fibrations $(X,B) \to (Z,A)$ and $\mathbb{R}$-divisors $0 \leq \Delta \leq B$ where the non-zero coefficients of $\Delta$ are greater or equal to $\delta$. Then the set of such $(X,\Delta) \to (Z,A)$ is relatively log bounded. 
\end{Thm}

\begin{Lem}\label{Lem log bdd from bdd}
Let $V$ be a set of klt log Calabi-Yau pairs with fixed index $N$ and dimension $n$, and $V^\prime$ be the set of varieties $X$ such that there exists some boundary divisor $B$ satisfying $(X,B) \in V$. 
Suppose $V^\prime$ is bounded. 

Then $V$ is log bounded. 
\end{Lem}

\begin{Pf}
By definition, there exists a projective morphism of finite type varieties $f: \mathcal{X} \to \mathcal{S}$ such that for any $X\in V^\prime$, there exists some $s\in \mathcal{S}$, satisfying $X \simeq \mathcal{X}_s$. By taking a stratification, we may assume $f$ is flat. 

Let $\mathcal{A}$ be a relatively very ample divisor on $\mathcal{X}$ over $\mathcal{S}$. Then there exists finitely many Hilbert polynomials $\chi(\mathcal{X}_s,\mathcal{O}_{\mathcal{X}_s}(m\mathcal{A}_s))$ for $s\in \mathcal{S}$. So, for any $X\in V^\prime$, there exists some very ample divisor $A$ on $X$ such that the Hilbert polynomial $\chi(X,mA)$ lies in a fixed finite set. 
In particular, $A^n$ and $K_X\cdot A^{n-1}$, as first two terms of the Hilbert polynomial, are bounded. 

Since $A^n$ and $NB\cdot A^{n-1}$ are bounded, by \cite[Lemma 2.20]{Bir19} 
, $V$ is log bounded. 

\hfill
\qedsymbol
\end{Pf}

\subsection{Marked contractions and lifting of automorphisms}

First we introduce marked contractions, following \cite[Definition 2.27]{Xu25}. 

\begin{Def}\label{Def marked contraction}
A $v$-marked contraction consists of the following data: 

(1) a pair $(X,\Delta)$ together with a contraction $\pi: X \to B$; 

(2) a very ample divisor $A$ on $B$ such that $A^{\dim B}\leq v$. 

We may write it as a $5$-tuple $(X,\Delta,B,\pi,A)$, or sometimes we write it as $\pi: (X,\Delta) \to (B,A)$. 

We say two $v$-marked contractions $(X,\Delta,B,\pi,A)$ and $(X^\prime,\Delta^\prime,B^\prime,\pi^\prime,A^\prime)$ are isomorphic if we have a commutative diagram 
\[\begin{tikzcd}
	X & {X^\prime} \\
	B & {B^\prime}
	\arrow["\phi", from=1-1, to=1-2]
	\arrow["\pi"', from=1-1, to=2-1]
	\arrow["{\pi^\prime}", from=1-2, to=2-2]
	\arrow["\psi"', from=2-1, to=2-2]
\end{tikzcd}\]
such that $\phi, \psi$ are isomorphisms,  $\phi_*\Delta = \Delta^\prime$, and $\psi_*A \equiv A^\prime$. 

We say a $v$-marked contraction $(X,\Delta,B,\pi,A)$ is a $v$-marked $K_X$-negative divisorial contraction (resp. $v$-marked Mori fiber space) if $\pi$ is a $K_X$-negative divisorial contraction (resp. Mori fiber space). 
\end{Def}

\begin{Rem}
For a fixed pair $(X,\Delta)$, we will often consider all possible SQM $X^\prime$ of $X$ together with a $v$-marked $K_{X^\prime}$-negative divisorial contraction or Mori fiber space of $X^\prime$. 

In this case, we may sometimes omit $X^\prime$ from the notation and just write $f: X \dashrightarrow (B,A)$. This makes sense as such $X^\prime$, if exists, is uniquely determined by $f$. Moreover, with this idea, we can talk about the action of ${\rm PsAut}(X,\Delta)$ on the set of $v$-marked $K_X$-negative divisorial contractions or Mori fiber spaces of SQMs of $X$. 
\end{Rem}

We generalise \cite[Theorem 5.4]{Xu25} to the pseudo-automorphisms case. We thank the anonymous referee for correcting the proof of \cite[Theorem 5.4]{Xu25}. The corrections are also applied in the following proof. 

\begin{Lem}(\cite[Theorem 5.4]{Xu25})\label{Lem lifting}
Let $(X,\Delta)$ be a  $\mathbb{Q}$-factorial Calabi-Yau pair, and $f: X \dashrightarrow (B,A)$ be a $v$-marked $K_X$-negative divisorial contractions or Mori fiber spaces of SQMs of $X$. 
Suppose that there are finitely many $v$-marked $K_X$-negative divisorial contractions or Mori fiber spaces of SQMs of $X$ up to ${\rm PsAut}(X,\Delta)$. 

Then there exists a finite index subgroup $G(B)$ of ${\rm Aut}(B)$ that lifts to ${\rm PsAut}(X,\Delta)$ up to the identity component ${\rm Aut}^0(B)$, i.e. for any $g\in G(B)$, there exists $s\in {\rm Aut}^0(B), g_X\in {\rm PsAut}(X,\Delta)$, such that the following diagram commutes: 
\[\begin{tikzcd}
	(X,\Delta) & (X,\Delta) \\
	B & B
	\arrow["{g_X}",dashed, from=1-1, to=1-2]
	\arrow["f",dashed, from=1-1, to=2-1]
	\arrow["f",dashed, from=1-2, to=2-2]
	\arrow["g\circ s", from=2-1, to=2-2]
\end{tikzcd}\]
\end{Lem}

\begin{Pf}
Let $\mathfrak{C}(X,\Delta,v)$ be the set of $v$-marked $K_X$-negative divisorial contractions or Mori fiber spaces of SQMs of $X$ modulo the action of ${\rm PsAut}(X,\Delta)$. Then $\mathfrak{C}(X,\Delta,v)$ is finite by assumption. 

Let $L$ be the subgroup of ${Aut}(B)$ consisting of elements that lift to ${PsAut}(X,\Delta)$. We write $K = {Aut}(B,[A])$. 

Then consider the double coset $L\backslash{Aut}(B)/K$. Observe that each element $LgK \in L\backslash{Aut}(B)/K$ gives an element $(X,\Delta,B,f,g_*A)$, and for any $k\in K$, $l\in L$, we have $(X,\Delta,B,f,g_*A) \simeq (X,\Delta,B,f,(lgk)_*A)$ by the following diagram
\[\begin{tikzcd}
	{(X,\Delta)} & {(X,\Delta)} & {(X,\Delta)} \\
	{(B,g_*A)} & {(B,(lg)_*A)} & {(B,(lgk)_*A)}
	\arrow["{\tilde{l}}", dashed, from=1-1, to=1-2]
	\arrow["f", dashed, from=1-1, to=2-1]
	\arrow["id", from=1-2, to=1-3]
	\arrow["f", dashed, from=1-2, to=2-2]
	\arrow["f", dashed, from=1-3, to=2-3]
	\arrow["l", from=2-1, to=2-2]
	\arrow["id", from=2-2, to=2-3]
\end{tikzcd}\]
where $\tilde{l}$ is any lift of $l$ to ${PsAut}(X,\Delta)$. 

Moreover, different elements of the double coset $L\backslash{Aut}(B)/K$ give different elements in $\mathfrak{C}(X,\Delta,v)$. 

So $L\backslash {Aut}(B)/K$ is finite since $\mathfrak{C}(X,\Delta,v)$ is finite. 

By \cite[Remark 2.6]{MZ18}, we have $[K:{Aut}^0(B)] <\infty$. So we deduce that the double coset $L\backslash{Aut}(B)/{Aut}^0(B)$ is finite. Since ${Aut}^0(B)$ is a normal subgroup of ${Aut}(B)$, we deduce that the coset $({Aut}^0(B)\cdot L)\backslash{Aut}(B)$ is also finite. 

Now we may take $G(B) = {Aut}^0(B)\cdot L$. 

\hfill
\qedsymbol
\end{Pf}

\subsection{Constructibility of isomorphic pairs}

\begin{Thm}\label{Thm extraction of strict Calabi-Yau pairs}
Let $\pi: (\mathcal{X},\mathcal{D}) \to \mathcal{S}$ be a projective contraction of finite type varieties, where $\mathcal{D}$ is a boundary divisor with $\mathbb{Q}$-coefficients, and $(X_0,\Delta_0)$ be a  $\mathbb{Q}$-factorial klt Calabi-Yau pair with $\mathbb{Q}$-coefficients. 

Then there exists a finite type morphism $f: \mathcal{T} \to \mathcal{S}$ such that $(\mathcal{X}_\mathcal{T},\mathcal{D}_\mathcal{T})$ splits as products, i.e. there exists a decomposition $\mathcal{T}  = \sqcup_i \mathcal{T}_i$ into connected components and isomorphisms $(\mathcal{X}_{\mathcal{T}_i},\mathcal{D}_{\mathcal{T}_i}) \simeq {\mathcal{T}_i} \times_{\mathbb{C}}(X_0^\prime,\Delta_0^\prime)$, where $(X_0^\prime,\Delta_0^\prime)$ is isomorphic in codimension $1$ with $(X_0,\Delta_0)$. 

Moreover, the image of $f$ contains all closed points $s\in \mathcal{S}$ such that $(\mathcal{X}_s,\mathcal{D}_s)$ is isomorphic in codimension $1$ with $(X_0,\Delta_0)$. 
\end{Thm}

\begin{Pf}
This follows from \cite[Theorem 3.21, Theorem 4.3]{Ser26}. 

\hfill
\qedsymbol
\end{Pf}

\subsection{$\mathbb{Q}$-factoriality in families}

\begin{Prop}\label{Prop Q-fact shrink}
Let $(X,\Delta)$ be a klt pair and $f: (X,\Delta) \to S$ be a projective flat morphism with klt fibers. Then there exists an \'etale morphism $T \to S$ and a $\mathbb{Q}$-factorial terminal model of $(X_T,\Delta_{X_T})$, say $(W,\Delta_W)$, such that for each closed point $t\in T$, the restriction $(W_t,\Delta_{W,t})$ is a $\mathbb{Q}$-factorial terminal model of $(X_{T,t},\Delta_{X_T,t})$. 
\end{Prop}

\begin{Pf}
Let $\eta$ be the generic point of $S$ and $(X_{\bar{\eta}},\Delta_{\bar{\eta}})$ be the geometric generic fiber. 

Then $(X_{\bar{\eta}},\Delta_{\bar{\eta}})$ admits a $\mathbb{Q}$-factorial terminal model, say $(W^\prime_{\bar{\eta}},\Delta_{W^\prime_{\bar{\eta}}}) \to (X_{\bar{\eta}},\Delta_{\bar{\eta}})$. 

Since $(W^\prime_{\bar{\eta}},\Delta_{W^\prime_{\bar{\eta}}})$ is of finite type over $\bar{\eta}$, it is defined in over a finite extension $\tilde{\eta}$ of $\eta$. 
Let $T^\prime \to S$ be an \'etale morphism corresponding to the function field extension $\tilde{\eta}/\eta$. 
Then by spreading out, we have a model $(W^\prime,\Delta_{W^\prime}) \to (X_{T^\prime},\Delta_{X_{T^\prime}})$, whose geometric generic fiber over $\bar{\eta}$ is $(W^\prime_{\bar{\eta}},\Delta_{W^\prime_{\bar{\eta}}}) \to (X_{\bar{\eta}},\Delta_{\bar{\eta}})$. 

By \cite[Proposition 3.5 (b)]{dFH11}, after shrinking $T^\prime$, we may assume every fiber of $(W^\prime,\Delta_{W^\prime}) \to T^\prime$ is terminal. 

By \cite[Lemma 21]{ST19}, a very general fiber of $(W^\prime,\Delta_{W^\prime}) \to T^\prime$ is isomorphic to the geometric generic fiber up to a field automorphism. In particular, a very general fiber of $(W^\prime,\Delta_{W^\prime}) \to T^\prime$ is terminal $\mathbb{Q}$-factorial. 

By \cite[Proposition 12.1.7]{KM92}, there exists an open subset $T \subset T^\prime$ such that for any closed point $t \in T$, the fiber of $(W^\prime,\Delta_{W^\prime}) \to T^\prime$ over $t$ is $\mathbb{Q}$-factorial. 

Then we may choose $(W,\Delta_W)$ to be the base change 
\[\begin{tikzcd}
	{(W,\Delta_W)} & {(W^\prime,\Delta_{W^\prime})} \\
	T & {T^\prime}
	\arrow[from=1-1, to=1-2]
	\arrow[from=1-1, to=2-1]
	\arrow[from=1-2, to=2-2]
	\arrow[from=2-1, to=2-2]
\end{tikzcd}\]
and by construction for each closed point $t\in T$, the restriction $(W_t,\Delta_{W,t})$ is a $\mathbb{Q}$-factorial terminal model of $(X_{T,t},\Delta_{X_T,t})$. 

\hfill
\qedsymbol

\end{Pf}

\begin{Rem}
The \'etale morphism $f$ is not necessarily surjective. 
\end{Rem}

\subsection{Deformation of divisors}

\begin{Lem} (\cite[Theorem 4.2]{FHS21}, \cite[Lemma 2.20]{FX26})\label{deformation lemma}
Let $(X_0,\Delta_0)$ be a projective terminal $\mathbb{Q}$-factorial pair with $\mathbb{Q}$-coefficients. 
Assume that $K_{X_0} + \Delta_0 \equiv 0$, $H^1(X_0, \mathcal{O}_{X_0}) = 0$ and $H^2(X_0, \mathcal{O}_{X_0}) = 0$. 
Given a deformation $(X,\Delta) \to (T, 0)$ of $(X_0,\Delta_0)$ over a smooth variety $T$ , then $(X,\Delta)$ is terminal
$\mathbb{Q}$-factorial, and $K_X+\Delta \sim_{\mathbb{Q},T} 0$ over a neighborhood of $0 \in T $. 
Furthermore, after an \'etale base change,  the following
facts hold:
\begin{enumerate}
    \item $\bar{\mathcal A}(X_\eta) \supset \bar{\mathcal A}(X_0)$;

    \item $\bar{\mathcal B}(X/T ) \subset \bar{\mathcal B}(X_0)$; and

    \item $\bar{\mathcal M}(X/T ) \supset \bar{\mathcal M}(X_0)$.

\end{enumerate}
\end{Lem}

We aim to generalize Lemma \ref{deformation lemma}(3) from $\bar{\mathcal M}(X/T ) \supset \bar{\mathcal M}(X_0)$ to $\bar{\mathcal M}(X/T )\cap \mathcal{B}(X/T) \supset \bar{\mathcal M}(X_0)\cap \mathcal{B}(X_0)$. 
To achieve this, we need the following auxiliary result, as in the proof of \cite[Theorem 4.2(3), Remark 4.3]{FHS21}. 

\begin{Lem}\label{deformation lemma2 curve}
Under the conditions of Lemma \ref{deformation lemma}, assume further that $T$ is a smooth affine curve and $(X,\Delta)/T$ admits a fiberwise log resolution. 
Then we have: 

\begin{enumerate}

\item[(1)]
For any $\mathbb{Q}$-divisor $D$ such that $[D_0]\in \bar{\mathcal M}(X_0)\cap \mathcal{B}(X_0)$ and $[D]\in \bar{\mathcal M}(X/T)\cap \mathcal{B}(X/T)$, 
we may run $K_X+\Delta+\epsilon D$-MMP on $(X,\Delta)$ over $T$, which ends with a minimal model $(X^\prime,\Delta^\prime+\epsilon D^\prime)$, and this MMP restricts to a $D_0$-negative birational contraction of the fiber over $0$;

\item[(2)] For any $\mathbb{Q}$-divisor $D$ such that $[D_0]\in \bar{\mathcal M}(X_0)\cap \mathcal{B}(X_0)$ and $[D]\in \bar{\mathcal M}(X/T)\cap \mathcal{B}(X/T)$, and any sufficiently divisible positive integer $m$ such that $mD$ is Cartier, the natural map $H^0(X,\mathcal{O}_{X}(mD)) \to H^0(X_0,\mathcal{O}_{X_0}(mD_0))$ is surjective. Moreover, $h^0(X_t,\mathcal{O}_{X_t}(mD_t))$ is constant for closed points $t\in U$ for some open neighbourhood $U$ of $0\in T$. 

\end{enumerate}
\end{Lem}

\begin{Pf}
First we prove (1): 

We may choose an effective representative of $D$. By replacing $D$ by $D - \lambda X_0$ for $\lambda = {\rm Coeff}_{X_0} D$, we may assume the support of $D$ does not contain $X_0$. 

We argue that we can apply \cite[Lemma 3.1]{HMX18} as \cite[Theorem 3.4]{FX26}.
By assumption, $(X_0,\Delta_0)$ is terminal, so $(X_0,\Delta_0+\epsilon D_0)$ is terminal for small positive $\epsilon$. So all the non-canonical centers are divisorial. But the diminished stable base locus of $D_0$ contains no divisors as $[D_0]\in \bar{\mathcal{M}}(X_0)$. So condition (3) of {\it op. cit.} is satisfied.
Note that $X_0$ is integral and $X/T$ is equidimensional.
For sufficiently small $\epsilon>0$, the pair $(X,\Delta+\epsilon D)$
is terminal, so every non-canonical center $V$ is a component of
$\Delta+\epsilon D$. After shrinking $T$ around $0$, we may assume
that every such $V$ meets $X_0$. Since $X$ is $\mathbb{Q}$-factorial
and $X_0$ is not contained in the support of $\Delta+\epsilon D$,
a positive Cartier multiple of $V$ restricts to an effective
Cartier divisor on $X_0$ with support $V\cap X_0$. 
Hence condition (2) of {\it op.\ cit.} is satisfied.

Lastly, we verify condition (1) for $(X,\Delta+\epsilon D)/T$. 
Since $(X,\Delta)/T$ is terminal and admits a fiberwise log resolution, $(X,\Delta+X_0)$ is plt. 
Since the support of $D$ does not contain $X_0$, there exists some $\epsilon>0$ such that $(X,\Delta+X_0+\epsilon D)$ is plt. 
Thus, condition (1) in {\it op. cit.} is satisfied.

By \cite[Lemma 3.1]{HMX18}, this MMP restricts to a $D_0$-negative birational contraction of the fiber over $0$.

Then we prove (2): 

Note that if $h^0(X_t,\mathcal{O}_{X_t}(mD_t))$ is constant for closed points $t\in U$ for some open neighbourhood $U$ of $0\in T$, by Grauert’s theorem, the natural map $f_*\mathcal{O}_X(mD) \otimes k(0) \to H^0(X_0,\mathcal{O}_{X_0}(mD_0))$ is an isomorphism. Then the natural map $H^0(X,\mathcal{O}_{X}(mD)) \to H^0(X_0,\mathcal{O}_{X_0}(mD_0))$ is surjective since $T$ is affine. 

So it suffices to show $h^0(X_t,\mathcal{O}_{X_t}(mD_t))$ is constant for closed points $t\in U$ for some open neighbourhood $U$ of $0\in T$. 

By (1), we may run $D$-MMP. 
Since $[D]\in \bar{\mathcal M}(X/T)\cap \mathcal{B}(X/T)$, this MMP consists of flips. Each flip in this MMP is defined in codimension $1$ points of the central fiber, as $\mathcal{D}_0$ is movable. 
In particular, over a neighbourhood $U$ of $0\in T$, this MMP restrict to an isomorphism in codimension $1$ in each fiber. 

Replacing $(X,\Delta)$ by the minimal model and replacing $T$ by $U$, we may assume $D$ is nef and big. Since $m$ is sufficiently divisible, we may still assume $mD$ is Cartier. 
By Kawamata-Viehweg vanishing, we know that $h^0(X_t,\mathcal{O}_{X_t}(mD_t)) = \chi(X_t,\mathcal{O}_{X_t}(mD_t))$ is a constant for closed points $t\in T$.

\hfill
\qedsymbol
\end{Pf}

With the auxiliary result above, we are ready to generalize Lemma \ref{deformation lemma}(3). 

Part (2) of the following lemma is similar to the proof of \cite[Theorem 3.4, Case $1$]{FX26}. Part (3) and (4) are parallel to the proof of \cite[Theorem 4.2 (3)]{FHS21}. 

\begin{Lem}\label{deformation lemma2}
Under the conditions of Lemma \ref{deformation lemma}, assume further that $T$ is affine and $(X,\Delta)/T$ admits a fiberwise log resolution. Then we have more relations: 
\begin{enumerate}
\item[(1)] 
For any $\mathbb{Q}$-divisor $D$ such that $[D_0]\in \bar{\mathcal M}(X_0)\cap \mathcal{B}(X_0)$ and $[D]\in \bar{\mathcal M}(X/T)\cap \mathcal{B}(X/T)$, and any sufficiently divisible positive integer $m$ such that $mD$ is Cartier, the natural map $H^0(X,\mathcal{O}_{X}(mD)) \to H^0(X_0,\mathcal{O}_{X_0}(mD_0))$ is surjective. 

\item[(2)]
For any $\mathbb{Q}$-divisor $D\in \bar{\mathcal M}(X/T )\cap \mathcal{B}(X/T)$ such that $D_0\in \bar{\mathcal M}(X_0)\cap \mathcal{B}(X_0)$, we may run $K_X+\Delta+\epsilon D$-MMP on $(X,\Delta)$ over $T$, which ends with a minimal model $(X^\prime,\Delta^\prime+\epsilon D^\prime)$, and this MMP restricts to a $D_0$-negative birational contraction of the fiber over $0$; 
    
\item[(3)] 
${\mathcal M}(X/T )^{\circ} \supset {\mathcal M}(X_0)^{\circ}$, and for any $\mathbb{Q}$-divisor $D$ on $X$ such that ${D}_0 \in {\mathcal M}(X_0)^{\circ}$, we have $Vol(D_\eta) = Vol(D_0)$;

\item[(4)] $\bar{\mathcal M}(X/T )\cap \mathcal{B}(X/T) \supset \bar{\mathcal M}(X_0)\cap \mathcal{B}(X_0)$. 
\end{enumerate}

\end{Lem}

\begin{Pf}
First we prove (1): 

By upper-semicontinuity theorem, $h^0(X_t,\mathcal{O}_{X_t}(mD_t))$ is upper-semicontinuous for closed points $t\in T$. In particular, for any sufficiently divisible $m$, there exists an open subset $U_m \subset T$ such that $h^0(X_t,\mathcal{O}_{X_t}(mD_t)) = h^0(X_{\eta},\mathcal{O}_{X_{\eta}}(mD_{\eta}))$ if and only if $t\in U_m$, where $\eta$ is the generic point of $T$. 

Choose a very general curve $C$ passing through $0 \in T$, and take base change to $C$. By Lemma \ref{deformation lemma2 curve}(2), $h^0(X_t,\mathcal{O}_{X_t}(mD_t))$ is constant for sufficiently divisible $m$ and $t\in V_m$, where $V_m$ is an open neighbourhood of $0 \in C$. Since $C$ is very general, we may assume $V_m\cap U_m$ is nonempty, so we must have $V_m\subset U_m$. In particular, we have $0 \in U_m$. 

By Grauert’s theorem, the natural map $f_*\mathcal{O}_X(mD) \otimes k(0) \to H^0(X_0,\mathcal{O}_{X_0}(mD_0))$ is an isomorphism, so the natural map $H^0(X,\mathcal{O}_{X}(mD)) \to H^0(X_0,\mathcal{O}_{X_0}(mD_0))$ is surjective. 

Then we prove (2): 

We argue that we can apply \cite[Lemma 3.1]{HMX18} as \cite[Theorem 3.4]{FX26}.
By assumption, $(X_0,\Delta_0)$ is terminal, so $(X_0,\Delta_0+\epsilon D_0)$ is terminal for small positive $\epsilon$. So all the non-canonical centers are divisorial. But the diminished stable base locus of $D_0$ contains no divisors as $[D_0]\in \bar{\mathcal{M}}(X_0)$. So condition (3) of {\it op. cit.} is satisfied.
Note that $X_0$ is integral and $X/T$ is equidimensional.
For sufficiently small $\epsilon>0$, the pair $(X,\Delta+\epsilon D)$
is terminal, so every non-canonical center $V$ is a component of
$\Delta+\epsilon D$. After shrinking $T$ around $0$, we may assume
that every such $V$ meets $X_0$. Since $X$ is $\mathbb{Q}$-factorial
and $X_0$ is not contained in the support of $\Delta+\epsilon D$,
a positive Cartier multiple of $V$ restricts to an effective
Cartier divisor on $X_0$ with support $V\cap X_0$. 
Hence condition (2) of {\it op.\ cit.} is satisfied.

Lastly, we verify condition (1) for $(X,\Delta+\epsilon D)/T$. As the first step, we verify condition (1) for $(X,\Delta)/T$. Since $(X,\Delta)/T$ is a flat family and $(X_0,\Delta_0)$ is terminal, by \cite[Theorem 4.54]{kollar_moduli}, we may choose general hyperplanes $H_1, \ldots, H_{\dim T}$ through $0 \in T$ such that $(X,\Delta+\sum P_j)$ is log canonical, where $P_j$ denotes the pullback of $H_j$ to $X$.
Furthermore, by assumption, $(X,\Delta)/T$ admits a fiberwise log resolution.
Thus, there exists a closed subset $Z$ of codimension at least 2 and with no vertical component over $T$ such that $(U,\Delta|_U)) \to T$ is a log smooth family, where $U = X\backslash Z$. 
In particular, the pair $(X,\Delta+\sum P_j)$ is log smooth at the generic point of each stratum of $\sum P_j$.
To conclude that $(X,\Delta+\sum P_j)$ is dlt, we then only have to show that the strata of $\sum P_j$ are the only log canonical centers of $(X,\Delta+\sum P_j)$.
Assume by contradiction that there exists another log canonical center $C$. 
Shrinking $T$ near $0$, we may assume $C\cap X_0\neq\emptyset$.
Then, by \cite[Corollary 4.41]{Kol13}, $X_0$ properly contains a log canonical center of $(X,\Delta+\sum P_j)$.
This is impossible, since $(X_0,\Delta_0)$ is terminal and it is the pair obtained by adjunction from $(X,\Delta+\sum P_j)$ by \cite[Theorem 4.54]{kollar_moduli}.
Thus, condition (1) in {\it op. cit.} is satisfied for $(X,\Delta)/T$. 

By Lemma \ref{deformation lemma2}(1), we may change $D$ in the $\mathbb{Q}$-linearly equivalence class, and assume that the support of $D$ does not contain $X_0$. So for sufficiently small $\epsilon$, $(X,\Delta+\epsilon D+\sum P_j)$ is dlt with the same lc places as $(X,\Delta+\sum P_j)$. Thus, condition (1) in {\it op. cit.} is satisfied for $(X,\Delta+\epsilon D)/T$. 

By \cite[Lemma 3.1]{HMX18}, this MMP restricts to a $D_0$-negative birational contraction of the fiber over $0$. 

Next we prove (3): 

The first inclusion ${\mathcal M}(X/T )^{\circ} \supset {\mathcal M}(X_0)^{\circ}$ follows directly from Lemma \ref{deformation lemma}  $(3)$. So it suffices to deal with the volumes. 

In order to prove the equality on volumes, we may shrink $T$ freely near $0$. 

We may run $K_X+\Delta+\epsilon D$-MMP on $(X,\Delta)$ over $T$, which ends with a minimal model $(X^\prime,\Delta^\prime+\epsilon D^\prime)$ by \cite{BCHM}. By (2), this MMP restricts to a $D_0$-negative birational contraction of the fiber over $0$.

In particular, we have relations $Vol(D_{\eta}) = Vol(D_{\eta}^\prime)$ and $Vol(D_0) = Vol(D_0^\prime)$. 

Since $D_\eta^\prime$ and $D_0^\prime$ are nef, their volume can be computed by the top intersection number, so we have $Vol(D_0^\prime) = Vol(D_{\eta}^\prime)$ by deformation invariance of the intersection numbers. 

So we conclude that $Vol(D_0) = Vol(D_{\eta})$.

Finally we prove (4):

By Lemma \ref{deformation lemma} (3), it suffices to show $\mathcal{B}(X/T) \supset \bar{\mathcal M}(X_0)\cap \mathcal{B}(X_0)$. 

Let $D$ be any divisor on $X$ such that $[D_0] \in \bar{\mathcal M}(X_0)\cap \mathcal{B}(X_0)$. 
Then there exists a sequence of $\mathbb{Q}$-divisors $D^i$ such that $[D^i_0] \in \mathcal{M}(X_0)^\circ$ such that $[D]$ is the limit of $[D^i]$ when $i\to \infty$. 

By (3), we have $Vol(D^i_\eta) = Vol(D^i_0)$. By continuity of the volume function on the pseudo-effective cone, we have $Vol(D_\eta) = Vol(D_0)>0$. So we conclude that $D_\eta$ is big. 

\hfill
\qedsymbol
\end{Pf}

\subsection{Perturbing coefficients}

\begin{Lem}\label{Lem pertubation}
Let $(X,\Delta)$ be a klt Calabi-Yau pair with $\mathbb{R}$-coefficients. Then there exists some $\mathbb{Q}$-divisor $\Delta^\prime$ with ${\rm Supp} \Delta = {\rm Supp} \Delta^\prime$, $(X,\Delta^\prime)$ is klt, and $(K_X+\Delta^\prime)\sim_{\mathbb{Q}}0$. 

Moreover, if we write $\Delta = \sum_{i=1}^na_i\Delta_i$, $\Delta^\prime = \sum_{i=1}^n b_i\Delta_i$, where $\Delta_i$ are prime divisors and $a_i\neq 0$, we may further assume $b_i=b_j$ if and only if $a_i=a_j$. 
\end{Lem}

\begin{Pf}

Let $\Delta = \sum_{i=1}^na_i\Delta_i$, where $\Delta_i$ are prime divisors and $a_i\neq 0$. 

Let $\Sigma \subset \mathbb{R}^n$ be the subset consisting of vectors $(\lambda_1,\dots,\lambda_n)$ such that $K_X+\sum_{i=1}^n\lambda_i\Delta_i$ is $\mathbb{R}$-Cartier and numerically trivial. 
We impose the additional rational linear equations $\lambda_i=\lambda_j$ whenever $a_i=a_j$. 

Then $\Sigma$ is an affine subspace of $\mathbb{R}^n$ defined over $\mathbb{Q}$ since numerical triviality is defined by intersection numbers with curves. 

In particular, rational points are dense in $\Sigma$. So we may find some $\mathbb{Q}$-divisor $\Delta^\prime = \sum_{i=1}^n b_i\Delta_i$ with $\sup_i|b_i-a_i|$ arbitrarily small. 


Then we have ${\rm Supp} \Delta = {\rm Supp} \Delta^\prime$ and  $(X,\Delta^\prime)$ is klt. By \cite[Theorem 4.2]{Amb05}, we have $(K_X+\Delta^\prime)\sim_{\mathbb{Q}}0$. 

\hfill
\qedsymbol
\end{Pf}

\section{The cone conjecture}

\begin{Lem}\label{Lem decomposition}
Assume Assumption \ref{Ass main} holds in dimension at most $d$. Let $(X,\Delta)$ be a $\mathbb{Q}$-factorial klt pair such that $X$ is rationally connected of dimension $d$, $\Delta\neq 0$, and $K_X+\Delta \sim_{\mathbb{Q}} 0$. 
Then we have a decomposition 
$$\mathcal{M}^e(X) = \bigcup_{f} P_f$$
where $f: X\dashrightarrow Y$ runs over all $K_X$-negative divisorial contractions or Mori fiber spaces of SQMs of $X$, and $P_f = \{ [D] \in \mathcal{M}^e(X)| D+\lambda K_X \equiv f^*A \text{ for some } A\in \mathcal{A}^e(Y) \text{ and } \lambda \geq 0\}$. 
\end{Lem}

\begin{Pf}
It suffices to show the left hand side is contained in the right hand side. 

Let $[D]\in \mathcal{M}^e(X)$ and $\lambda$ be the maximal real number such that $[D+\lambda K_X]\in \overline{\mathcal{M}}(X)$. 
Note that $\lambda$ exists since $\Delta\neq 0$. 
Choose an effective $\mathbb R$-divisor $D$ representing $[D]$. 
Note that $\epsilon(D+\lambda K_X) \sim_{\mathbb{R}} K_X+(1-\epsilon\lambda)\Delta+\epsilon D$ and $(X,(1-\epsilon\lambda)\Delta+\epsilon D)$ is klt for small $\epsilon>0$. 
By \cite[Theorem A.1]{JLX26}, we have $[D+\lambda K_X] \in \mathcal{M}^e(X)$. 
Moreover, we may run $(D+\lambda K_X)$-MMP, which consists of a sequence of log flips and terminates with a good minimal model $\alpha: X \dashrightarrow X^\prime$ by Assumption \ref{Ass main} and \cite[Theorem 1.7]{HH20}. 
Since $\alpha_*D+\lambda K_{X^\prime}$ is semiample, we have a finite decomposition $\alpha_*D+\lambda K_{X^\prime} \sim_{\mathbb{R}} \sum_i \lambda_iL_i$, where $\lambda_i$ is a positive real number and $L_i$ is a semiample Cartier divisor for each $i$. 

By maximality of $\lambda$, we have $[K_{X^\prime}+N(\alpha_*D+\lambda K_{X^\prime})] \notin \overline{\mathcal{M}}(X^\prime)$ for sufficiently large integer $N$. 

Note that $\epsilon N^{-1}(K_{X^\prime}+N(\alpha_*D+\lambda K_{X^\prime})) \sim_{\mathbb{R}} K_{X^\prime}+(1-\epsilon\lambda-\epsilon N^{-1})\Delta^\prime+\epsilon \alpha_*D$ and $(X^\prime,(1-\epsilon\lambda-\epsilon N^{-1})\Delta^\prime+\epsilon \alpha_*D)$ is klt for small $\epsilon>0$. We may run $K_{X^\prime}+N(\alpha_*D+\lambda K_{X^\prime})$-MMP on $X^\prime$. By  \cite[Corollary A.8(2)b), Corollary A.8(3)]{Xu24}, this MMP is $\alpha_*D+\lambda K_{X^\prime}$-trivial. We may choose a terminated sequence of MMP by Assumption \ref{Ass main} and \cite[Theorem 1.7]{HH20}. 

Since $[K_{X^\prime}+N(\alpha_*D+\lambda K_{X^\prime})]\notin \overline{\mathcal{M}}(X^\prime)$, this MMP must contain a divisorial contraction or a Mori fiber space. 
In particular, there exist a sequence of $K_X$-flips $\gamma: X^\prime \dashrightarrow X^{*}$ which are $\alpha_*D+\lambda K_{X^\prime}$-trivial and a $K_{X^{*}}$-negative divisorial contraction or Mori fiber space $\delta: X^* \to Z$ which is $\alpha_*D+\lambda K_{X^\prime}$-trivial. 

In this case, we have $[D]\in P_f$ for $f = \delta\circ \gamma\circ \alpha$. 

\hfill
\qedsymbol
\end{Pf}

\begin{Lem}\label{Lem polyhedral}
Assume Assumption \ref{Ass main} holds in dimension at most $d$. 
Let $(X,\Delta)$ be a $\mathbb{Q}$-factorial klt pair of dimension $d$ such that $X$ is rationally connected and $K_X+\Delta \sim_{\mathbb{Q}} 0$. 
Let $f:X \dashrightarrow Y$ be a $K_X$-negative divisorial contractions or a Mori fiber spaces of a SQMs of $X$. 
Let $\Pi\subset \mathcal{A}^e(Y)$ be a rational polyhedral cone. 

Then $P_{f,\Pi} = \{ [D] \in \mathcal{M}^e(X)| D+\lambda K_X \equiv f^*A \text{ for some } A\in \Pi \text{ and } \lambda \geq 0\}$ is rational polyhedral. 
\end{Lem}

\begin{Pf}
Let $E_1, \dots, E_j$ be a set of generators of $\Pi$. 
Let $D_1,\dots, D_k$ be the irreducible components of the supports of $f^{-1}(E_i)$, $1\leq i\leq j$, and $D_{k+1}, \dots, D_{k+l}$ be the irreducible components of the support of $\Delta$. 

Then we have a natural affine map $\tau: [0,1]^{k+l} \to N^1(X)$, $(d_1,\dots, d_{k+l}) \mapsto K_X+\sum_{i=1}^{k+l}d_iD_i$. We may write $\Delta = \sum_{i=1}^{k+l}\delta_iD_i$, where $\delta_i\geq 0$ are non-negative rational numbers. 

Let $T$ be the subset of $[0,1]^{k+l}$ consisting of $(d_1,\dots, d_{k+l})\in [0,1]^{k+l}$ such that $(X,\sum_{i=1}^{k+l}d_iD_i)$ is log canonical. Let $M$ be the subset of $T$ consisting of $(d_1,\dots, d_{k+l})\in [0,1]^{k+l}$ such that the numerical class of $\tau(d_1,\dots, d_{k+l}) = K_X+\sum_{i=1}^{k+l}d_iD_i$ lies in $\mathcal{M}^e(X)$. 

Clearly $T$ is rational polyhedral. By  \cite[Theorem A.5]{Xu24}, $M$ is rational polyhedral. 

Let $f^*: N^1(Y) \to N^1(X)$ be the natural map induced by pullback. 
Let $\Sigma$ (resp. $\bar{\Sigma}$, $\bar{\Sigma}^\prime$) be the cone in $N^1(X)$ generated by the polyhedral convex set $\tau(M)$ (resp. $\tau([0,1]^{k+l})$, $\tau(T)$). 
Let $S = \{[D-\lambda K_X]|D\in f^*\Pi, \lambda\geq 0\}$. We claim that $\bar{\Sigma} = \bar{\Sigma}^\prime$. 

Indeed, since $T \subset [0,1]^{k+l}$, we have $\bar{\Sigma}^\prime \subset \bar{\Sigma}$. On the other hand, for any $K_X+\sum_{i=1}^{k+l}d_iD_i \in \tau([0,1]^{k+l})$, we have $K_X+\sum_{i=1}^{k+l}(\epsilon d_i+(1-\epsilon )\delta_i)D_i \in \tau(T)$ for sufficiently small $\epsilon$, since $(X,\Delta)$ is klt and klt is an open condition. This shows that $\tau(T) \subset \bar{\Sigma}^\prime$, so $\bar{\Sigma} \subset \bar{\Sigma}^\prime$.

Then we claim that $P_{f,\Pi} = \Sigma\cap S$. 

Indeed, by definition, we have $\tau(M) \subset \mathcal{M}^e(X)$. Since $\mathcal{M}^e(X)$ is a cone, we have $\Sigma\subset \mathcal{M}^e(X)$. So we have $\Sigma\cap S\subset \mathcal{M}^e(X)\cap S = P_{f,\Pi}$. On the other hand, by construction, we have $S\subset \bar{\Sigma} = \bar{\Sigma}^\prime$, so $P_{f,\Pi} = \mathcal{M}^e(X)\cap S  \subset \mathcal{M}^e(X) \cap \bar{\Sigma}^\prime = \Sigma$. Since $P_{f,\Pi} \subset S$, we deduce the reverse inclusion $P_{f,\Pi}   \subset \Sigma\cap S$. 

So $P_{f,\Pi}$ is rational polyhedral since $\Sigma\cap S$ is rational polyhedral. 

\hfill
\qedsymbol
\end{Pf}

\begin{Lem}\label{Lem cone conj lower}
Assume Assumption \ref{Ass main} holds in dimension at most $d$. 

Let $(X,\Delta)$ be a rationally connected $\mathbb{Q}$-factorial klt Calabi-Yau pair in dimension $d$ such that
$\Delta\neq 0$
, and the Picard number $\rho(X)\leq n$. 

Let $X \dashrightarrow Y_i$ be a $K_X$-negative divisorial contractions or Mori fiber spaces of SQMs of $X$. Then $Y_i$ admits a structure of klt Calabi-Yau pair $(Y_i,\Delta_i)$. 

Moreover, assume Theorem \ref{Thm_B}$_{d,n-1}$, Theorem \ref{Thm main cone}$_{d^\prime}$, $d^\prime< d$ hold. Then the cone conjecture holds for $(Y_i,\Delta_i)$. 
\end{Lem}

\begin{Pf}
If $f_i$ is a divisorial contraction of some SQM of $X$, $Y_i$ admits a structure of klt Calabi-Yau pair $(Y_i,\Delta_i)$, where $\Delta_i = f_{i*}\Delta$. By \cite[Proposition 3.36]{KM98}, $Y_i$ is $\mathbb{Q}$-factorial and $\rho(Y_i) = \rho(X)-1$. Moreover, $Y_i$ is rationally connected since they are images of rationally connected varieties. Furthermore, we have $\Delta_i\neq 0$ since $f_i$ is $\Delta$-positive. By Theorem \ref{Thm_B}$_{d,n-1}$, the cone conjecture holds for $(Y_i,\Delta_i)$. 

If $f_i$ is a Mori fiber space, by Lemma \ref{Lem pertubation}, we may assume $\Delta$ has $\mathbb{Q}$-coefficients. By canonical bundle formula and b-semiampleness, see \cite[Theorem 1.5]{BFMT25}, $Y_i$ admits a structure of klt Calabi-Yau pair $(Y_i,\Delta_i)$. 
Moreover, by \cite[Proposition 3.36]{KM98}, $Y_i$ is $\mathbb{Q}$-factorial and $\rho(Y_i) = \rho(X)-1$ for $i\in \{1,\dots, k\}$. Furthermore, $Y_i$ is rationally connected since they are images of rationally connected varieties. 
By Theorem \ref{Thm main cone}$_{d^\prime}$, $d^\prime<d$, the cone conjecture holds for $(Y_i,\Delta_i)$. 

\hfill
\qedsymbol
\end{Pf}

\begin{Lem}\label{Lem1}
Theorem \ref{Thm_A}$_{d,n}$,  Theorem \ref{Thm_B}$_{d,n-1}$, and Theorem \ref{Thm main cone}$_{d^\prime}$, $d^\prime< d$ imply Theorem \ref{Thm_B}$_{d,n}$.  
\end{Lem}

\begin{Pf}
Let $(X, \Delta)$ be a
rationally connected $\mathbb{Q}$-factorial klt Calabi-Yau pair in dimension $d$ such that $\Delta\neq 0$, and the Picard number
$\rho(X) \leq n$.

By Lemma \ref{Lem decomposition}, we have a decomposition $$\mathcal{M}^e(X) = \bigcup_{f} P_f$$
where $f: X\dashrightarrow X^\prime \to  Y$ runs over all $K_{X^\prime}$-negative divisorial contractions or Mori fiber spaces of some SQM $X^\prime$ of $X$, and $P_f = \{ [D] \in \mathcal{M}^e(X)| D+\lambda K_X \equiv f^*A \text{ for some } A\in \mathcal{A}^e(Y) \text{ and } \lambda \geq 0\}$. 

By Theorem \ref{Thm_A}$_{d,n}$, for any $v>0$, the set of $v$-marked $K_{X^\prime}$-negative divisorial contractions or Mori fiber spaces of some SQM $X^\prime$ of $X$ is finite up to ${ \rm PsAut}(X,\Delta)$. 
Moreover, there exists some $v_0$ such that any $K_{X^\prime}$-negative divisorial contraction or Mori fiber space of some SQM $X^\prime$ of $X$ is $v_0$-marked. 

Let $f_i : X \dashrightarrow (Y_i,A_i)$, $i\in \{1,\dots, k\}$ be a finite set of representatives of $v_0$-marked $K_X$-negative divisorial contractions or Mori fiber spaces of SQMs of $X$. 

By Lemma \ref{Lem cone conj lower}, $Y_i$ admits a structure of klt Calabi-Yau pair $(Y_i,\Delta_i)$, and the cone conjecture holds for $(Y_i,\Delta_i)$. 

Then we prove that there exists some rational polyhedral cones $\Pi_i \subset P_{f_i}$ such that $$\mathcal{M}^e(X) = \bigcup_{i} {\rm PsAut}(X,\Delta) \cdot \Pi_i$$

We may write $f_i: X \dashrightarrow X_i \to (Y_i,A_i)$, where $X_i$ is a SQM of $X$. 

By Lemma \ref{Lem lifting}, 
there exists a finite index subgroup $G(Y_i)$ of ${\rm Aut}(Y_i)$ that lifts to ${\rm PsAut}(X,\Delta)$ up to the identity component ${\rm Aut}^0(Y_i)$, i.e. for any $g\in G(Y_i)$, there exists $s\in {\rm Aut}^0(Y_i), g_X\in {\rm PsAut}(X,\Delta)$, such that the following diagram commutes: 
\[\begin{tikzcd}
	(X,\Delta) & (X,\Delta) \\
	Y_i & Y_i
	\arrow["{g_X}",dashed, from=1-1, to=1-2]
	\arrow["f",dashed, from=1-1, to=2-1]
	\arrow["f",dashed, from=1-2, to=2-2]
	\arrow["g\circ s", from=2-1, to=2-2]
\end{tikzcd}\]

Since $Y_i$ admits a log Calabi-Yau pair structure $(Y_i,\Delta_i)$ and the movable cone conjecture holds for $(Y_i,\Delta_i)$ by Lemma \ref{Lem cone conj lower}, and the movable cone conjecture implies the nef cone conjecture by \cite[Theorem 3.1]{Xu24} and Assumption \ref{Ass main} for $Y_i$, we have 
$$\mathcal{A}^e(Y_i) = {\rm Aut}(Y_i,\Delta_i) \cdot \Pi_i$$
where $\Pi_i$ is a rational polyhedral cone for each $i$. 

Let $\Sigma_i$ be the convex hull of $\cup_{g\in {\rm Aut}(Y_i)/G(Y_i)}g_*\Pi_i$. Then $\Sigma_i$ is rational polyhedral and we have 
$$\mathcal{A}^e(Y_i) = G(Y_i) \cdot \Sigma_i$$

Let $\Pi_i = P_{f_i,\Sigma_i} = \{ [D] \in \mathcal{M}^e(X)| D+\lambda K_X \equiv f_i^*A \text{ for some } A\in \Sigma_i \text{ and } \lambda \geq 0\}$. 

Then we deduce that 
\begin{equation*}
\begin{split}
\mathcal{M}^e(X) &= \bigcup_{f} P_f = \bigcup_i{\rm PsAut}(X,\Delta) \cdot P_{f_i} \\
&= \bigcup_i\bigcup_{g\in G(Y_i)}{\rm PsAut}(X,\Delta) \cdot P_{f_i,g\Sigma_i} \\
\end{split}
\end{equation*}

For any $g\in G(Y_i)$, let $g_X \in {\rm PsAut}(X,\Delta)$ be a lifting of $g\circ s$ for some $s \in {\rm Aut}^0(Y_i)$, then $P_{f_i,g\Sigma_i} = P_{f_i,gs\Sigma_i} = g_XP_{f_i,\Sigma_i}$ since ${\rm Aut}^0(Y_i)$ acts trivially on $N^1(Y_i)$. 
So we have 
\begin{equation*}
\begin{split}
\mathcal{M}^e(X) 
&= \bigcup_i\bigcup_{g\in G_i}{\rm PsAut}(X,\Delta) \cdot P_{f_i,g\Sigma_i} \\
&= \bigcup_i{\rm PsAut}(X,\Delta) \cdot P_{f_i,\Sigma_i}\\
&= \bigcup_i{\rm PsAut}(X,\Delta) \cdot \Pi_i
\end{split}
\end{equation*}

Finally, let $\Pi$ be the convex hull of the union $\cup_i\Pi_i$, then we have 
\begin{equation*}
\begin{split}
\mathcal{M}^e(X) 
={\rm PsAut}(X,\Delta) \cdot \Pi
\end{split}
\end{equation*}

So Theorem \ref{Thm_B}$_{d,n}$ holds by \cite[Theorem 2.22]{Xu24}. Note that the movable cone conjecture implies the nef cone conjecture by Assumption \ref{Ass main} and \cite[Theorem 3.1]{Xu24}. 

\hfill
\qedsymbol
\end{Pf}

\section{Boundedness of rationally connected pairs}

\begin{Lem}\label{Lem2}
Theorem \ref{Thm_B}$_{d,n}$ implies Theorem \ref{Thm_C}$_{d,n}$. 
\end{Lem}

\begin{Pf}
Let $V_{d,n,N}$ be the set of projective klt pairs $(X,B)$ where

$\bullet$ $X$ is rationally connected of dimension $d$, and $B\neq 0$, 

$\bullet$ $N(K_X +B) \sim 0$, and

$\bullet$ $X$ admits a projective small $\mathbb{Q}$-factorialization
$X'\to X$ with $\rho(X^\prime)\leq n$. 

Let $V^q_{d,n,N}\subset V_{d,n,N}$ consist of the pairs $(X,B)$ for which
$X$ is $\mathbb{Q}$-factorial. Every pair in $V_{d,n,N}$ is isomorphic
in codimension $1$ to a pair in $V^q_{d,n,N}$, by taking a projective small
$\mathbb{Q}$-factorialization with Picard number at most $n$ and
the strict transform of the boundary.

\hfill

\noindent \textbf{Step 1.} Construction of a good family realizing boundedness in codimension $1$. 

By \cite[Theorem 1.5]{BDCS20}, $V_{d,n,N}$ is bounded in codimension $1$. 

More precisely, by \cite[Proposition 2.10]{BDCS20}, we have a projective morphism $h \colon (\mathcal{X},\mathcal{B}) \to \mathcal{Y}$, such that for each $(X,B)\in V_{d,n,N}$, there exists some closed point $y\in \mathcal{Y}$, such that $(X,B)$ and $(\mathcal{X}_y,\mathcal{B}_y)$ are isomorphic in codimension $1$, and we may assume $(\mathcal{X}_y,\mathcal{B}_y) \in V^q_{d,n,N}$ by applying \cite[Theorem 1.3]{Bir22} to small $\mathbb{Q}$-factorial modifications of pairs in the family $h$. 

By discarding some open subsets, we may assume the points $y\in \mathcal{Y}$ such that $(\mathcal{X}_y, \mathcal{B}_y)\in V^q_{d,n,N}$ are dense in $\mathcal{Y}$. 

By taking a stratification of the base $\mathcal{Y}$, we may further assume $\mathcal{Y}$ is smooth and affine, and $h$ is flat with klt fibers. By Proposition \ref{Prop Q-fact shrink}, up to an \'etale base change, we may assume $(\mathcal{X},\mathcal{B})$ admits a $\mathbb{Q}$-factorial terminal model, say $r \colon (\mathcal{W},\mathcal{B}_{\mathcal{W}}) \to (\mathcal{X},\mathcal{B})$, which gives a $\mathbb{Q}$-factorial terminal model fiberwisely. Moreover, we may assume that the exceptional divisor $\mathcal{E} = \sum_i \mathcal{E}_i$ of $r\colon (\mathcal{W},\mathcal{B}_{\mathcal{W}}) \to (\mathcal{X},\mathcal{B})$ restricts to the exceptional divsor fiberwisely. 

For each $y\in \mathcal{Y}$ such that $(\mathcal{X}_y, \mathcal{B}_y) \in V^q_{d,n,N}$, there exists an \'etale neighborhood such that the results of Lemma \ref{deformation lemma} hold for $(\mathcal{W},\mathcal{B}_{\mathcal{W}})/\mathcal{Y}$;
notice that the required vanishing in cohomology holds since the pairs under consideration are rationally connected. Up to a further stratification, we may assume $(\mathcal{W},\mathcal{B}_{\mathcal{W}})/\mathcal{Y}$ admits a fiberwise log resolution, so that Lemma \ref{deformation lemma2} applies. 

By \cite[Corollary 3.5.3]{Kol96}, the geometric fiber of $h \colon (\mathcal{X},\mathcal{B}) \to \mathcal{Y}$ is rationally connected. 
By \cite[Theorem 8]{Sch16}, the Picard number equals the rank of the second cohomology with $\mathbb{Z}$-coefficients. In particular, after stratifying $\mathcal{Y}$, we may assume the Picard number is locally constant. Since the geometric fiber is isomorphic to a very general fiber by \cite[Lemma 21]{ST19}, we deduce that the geometric generic fiber has Picard number at most $n$. 
By Theorem \ref{Thm_B}$_{d,n}$, the movable cone conjecture holds for the geometric generic fiber of $h \colon (\mathcal{X},\mathcal{B}) \to \mathcal{Y}$. 
By \cite[Theorem 6.6]{LZ22}, after a further \'etale base change, the relative movable cone conjecture holds for $h \colon (\mathcal{X},\mathcal{B}) \to \mathcal{Y}$. 

In sum, by the above process and Noetherian induction, we obtain a projective morphism $h \colon (\mathcal{X},\mathcal{B}) \to \mathcal{Y}$, such that

$\bullet$ $\mathcal{Y}$ is smooth and affine, and $h$ is flat with klt fibers; 

$\bullet$ for each $(X,B)\in V_{d,n,N}$, there exists some closed point $y\in \mathcal{Y}$, such that $(X,B)$ and $(\mathcal{X}_y,\mathcal{B}_y)$ are isomorphic in codimension $1$, and $(\mathcal{X}_y,\mathcal{B}_y) \in V^q_{d,n,N}$; 

$\bullet$ the points $y\in \mathcal{Y}$ such that $(\mathcal{X}_y, \mathcal{B}_y) \in V^q_{d,n,N}$ are dense in $\mathcal{Y}$;  

$\bullet$ $(\mathcal{X},\mathcal{B})$ admits a $\mathbb{Q}$-factorial terminal model, say $r \colon (\mathcal{W},\mathcal{B}_{\mathcal{W}}) \to (\mathcal{X},\mathcal{B})$, which gives a $\mathbb{Q}$-factorial terminal model fiberwisely; 

$\bullet$ the exceptional divisor $\mathcal{E} = \sum_i \mathcal{E}_i$ of $r\colon (\mathcal{W},\mathcal{B}_{\mathcal{W}}) \to (\mathcal{X},\mathcal{B})$ restricts to the exceptional divisor fiberwisely;

$\bullet$ for each closed point $y\in \mathcal{Y}$ with $(\mathcal{X}_y, \mathcal{B}_y) \in V^q_{d,n,N}$, Lemma \ref{deformation lemma} and Lemma \ref{deformation lemma2} holds for the connected component of $(\mathcal{W},\mathcal{B}_{\mathcal{W}})/\mathcal{Y}$ containing $y$, 

$\bullet$ the relative movable cone conjecture holds for $h$. 

Let $h_i \colon (\mathcal{X}_i,\mathcal{B}_i) \to \mathcal{Y}_i$, $r_i\colon (\mathcal{W}_i,\mathcal{B}_{\mathcal{W}_i})\to  (\mathcal{X}_i,\mathcal{B}_i)$, $1\leq i\leq k$ be the connected components of $h$, $r$. 

\hfill

\noindent \textbf{Step 2.} Application of the cone conjecture

By the relative movable cone conjecture and
\cite[Proposition 5.3(2)]{LZ22}, there are only finitely many small
$\mathbb{Q}$-factorial modifications of $\mathcal{X}_i$ up to
isomorphism over $\mathcal{Y}_i$. Each such modification, with
the strict transform of $\mathcal{B}_i$, is again a klt Calabi--Yau
fiber space over $\mathcal{Y}_i$ and satisfies the movable cone conjecture. By \cite[Theorem 1.5]{Li23}, 
the targets of birational contraction morphisms from these models
are finite up to isomorphism over $\mathcal{Y}_i$.
Let $\bar{h}$ be the disjoint union of all such small $\mathbb{Q}$-factorial modifications and birational contractions starting from them. 

We claim that every variety $X$ such that there exists some boundary $B$ with $(X,B) \in V_{d,n,N}$ appears as a closed fiber in the family $\bar{h}$. 

By assumption, there exists some closed point $y\in \mathcal{Y}$, such that $(X,B)$ and $(\mathcal{X}_y,\mathcal{B}_y)$ are isomorphic in codimension $1$, and $(\mathcal{X}_y,\mathcal{B}_y) \in V^q_{d,n,N}$. We may assume $y\in \mathcal{Y}_i$. 

Let $t: (W,B_W) \to (X,B)$ be a terminal model of $(X,B)$. 
Since $(X,B)$ and $(\mathcal{X}_y,\mathcal{B}_y)$ are isomorphic in codimension $1$, and they are crepant since $K_X+B \equiv 0$, we have $(W,B_W)$ and $(\mathcal{W}_y,\mathcal{B}_{\mathcal{W}_y})$ are isomorphic in codimension $1$. 
Let $A$ be an ample divisor on $X$, and $t^*(A)$ be the pullback of $A$ to $W$. 
Let $A^{\prime}$ be strict transform of $t^*(A)$ to $\mathcal{W}_y$. Then $A^\prime$ is movable since $t^*(A)$ is semiample. 

By Lemma \ref{deformation lemma2} (4), $A^{\prime}$ deforms to an effective divisor $\mathcal{D} \in \bar{\mathcal{M}}(\mathcal{W}_i/\mathcal{Y}_i)\cap \mathcal{B}(\mathcal{W}_i/\mathcal{Y}_i)$ up to linear equivalence. 





By running $\mathcal{D}$-MMP and considering the Iitaka fibration, we have a small birational map and a birational morphism $\mathcal{W}_i \stackrel{u}{\dashrightarrow} \mathcal{W}^{min}_i \stackrel{v}{\to} \mathcal{Z}$ over $\mathcal{Y}_i$. Moreover, by Lemma \ref{deformation lemma2}(2) and \cite[Lemma 2.24(a)]{FX26}, this MMP restricts to a semiample model and the corresponding Iitaka fibration $\mathcal{\mathcal{W}}_y \stackrel{u_y}{\dashrightarrow} \mathcal{W}_y^{min} \stackrel{v_y}{\to} \mathcal{Z}_y$. By \cite[Lemma 2.2]{CLLZ25}, we have $\mathcal{Z}_y\simeq X$. 

Now we argue that the induced map $\mathcal{X}_i \dashrightarrow \mathcal{Z}$ is a birational contraction. 
Let $\mathcal{E}^i$ be the reduced exceptional divisor of $r_i$. It suffices to show that the strict transform of $\mathcal{E}^i$, say $\mathcal{E}^{i,min}$, is contracted by the Iitaka fibration $v$. 
By construction, $\mathcal{E}^i_y$ is the exceptional divisor of $\mathcal{W}_y \to \mathcal{X}_y $. 
In particular, $\mathcal{E}_y^{i,min}$ is contracted by $v_y$. 
We note that the strict transform commutes with restriction to the fiber over $y$ since each flop in the $\mathcal{D}$-MMP is defined in codimension $1$ points of the central fiber, as $\mathcal{D}_0$ is movable. 
Let $\mathcal{G} = v(\mathcal{E}^{i,min})$, then we have $\dim \mathcal{G}_y<\dim X-1$. By upper semicontinuity of fiber dimensions, we have $\dim \mathcal{G}<\dim X+\dim \mathcal{Y}_i-1= \dim \mathcal{E}^{i,min}$. So we conclude that the induced map  $\mathcal{X}_i \dashrightarrow \mathcal{Z}$ is a birational contraction. 

Then the family $\mathcal{Z}\to \mathcal{Y}_i$ appears as a component of $\bar{h}$, and we have $\mathcal{Z}_y \simeq X$. 

So the set of varieties $X$ such that there exists some boundary $B$ with $(X,B) \in V_{d,n,N}$ is bounded. 

Finally, by Lemma \ref{Lem log bdd from bdd}, $V_{d,n,N}$ is log bounded. 

\hfill
\qedsymbol

\end{Pf}

\section{Finiteness of divisorial contractions}

\begin{Lem}\label{Lem bounded boundary}
Let $N,d$ be positive integers. Then there exists a positive integer $M = M(N,d)$ satisfying the following: 

Let $(X,\Delta)$ be a rationally connected $\mathbb{Q}$-factorial klt Calabi-Yau pair of dimension $d$,  and $N(K_X+\Delta)\sim 0$. Let $\alpha: X \dashrightarrow X^\prime$ be a small $\mathbb{Q}$-factorial modification, and $f:X^\prime \to Y$ be a Fano type contraction. 

Then $Y$ admits a boundary divisor $\Delta_Y$ such that $(Y,\Delta_Y)$ is klt, and $M(K_Y+\Delta_Y)\sim 0$. 
\end{Lem}

\begin{Pf}
Replacing $X$ by $X^\prime$, we may assume $\alpha = id$. 

Consider the canonical bundle formula
$$N(K_X+\Delta)\sim N f^*(K_Y+B_Y+M_Y)$$

Since $f$ is a contraction, we have $N(K_Y+B_Y+M_Y) \sim 0$. 

By effective $b$-semiampleness of Fano type contractions, see \cite[Corollary 7.8]{BFMT25}, there exists a positive integer $I = I(N,d)>1$, such that $IM_Y$ is $b$-Cartier and $b$-free. We may choose a general representative $D \sim IM_Y$. Then $(Y,B_Y+\frac{1}{I}D)$ is klt and $IN(K_Y+B_Y+\frac{1}{I}D) \sim IN(K_Y+B_Y+M_Y) \sim 0$. 

So we may choose $M = IN$ and $\Delta_Y = B_Y+\frac{1}{I}D$. 

\hfill
\qedsymbol
\end{Pf}

\begin{Lem}\label{Lem bdd of base}
Assume Theorem \ref{Thm_C}$_{d,n}$ and  Theorem \ref{Thm main bounded}$_{d^\prime}$, $d^\prime<d$. 
Let $(X,\Delta)$ be a fixed rationally connected $\mathbb{Q}$-factorial klt Calabi-Yau pair of dimension $d$ and Picard number $n+1$, and $\Delta\neq 0$. 

Let $X^\prime$ be a small $\mathbb{Q}$-factorial modification of $X$, and $X^\prime \to Y$ be a $K_{X^\prime}$-negative divisorial contraction or Mori fiber space. 

Then the set of such $Y$ is bounded. 
\end{Lem}

\begin{Pf}
By perturbing coefficients, see Lemma \ref{Lem pertubation}, we may assume $\Delta$ is a $\mathbb{Q}$-divisor. Then there exists some positive integer $N$ such that $N(K_X+\Delta) \sim 0$. 

By Lemma \ref{Lem bounded boundary}, $Y$ admits a boundary divisor $\Delta_Y$ such that $(Y,\Delta_Y)$ is klt, and $M(K_Y+\Delta_Y)\sim 0$ for some universal constant $M$. Moreover, $\dim Y\leq \dim X$, and when $\dim Y= \dim X$, we must have $\Delta_Y\neq 0$ since $f$ is $\Delta$-positive. 

By Theorem \ref{Thm_C}$_{d,n}$ and  Theorem \ref{Thm main bounded}$_{d^\prime}$, the set of such $Y$ is bounded. 

\hfill
\qedsymbol
\end{Pf}

\begin{Lem}\label{Lem3}
Theorem \ref{Thm_C}$_{d,n}$ and  Theorem \ref{Thm main bounded}$_{d^\prime}$, $d^\prime< d$ imply Theorem \ref{Thm_A}$_{d,n+1}$.
\end{Lem}

\begin{Pf}
Let $(X,\Delta)$ be a fixed rationally connected klt Calabi-Yau pair of dimension $d$ and Picard number $n+1$, and $\Delta\neq 0$. By perturbing coefficients, see Lemma \ref{Lem pertubation}, we may assume $\Delta$ is a $\mathbb{Q}$-divisor. 

Let $X^\prime$ be a small $\mathbb{Q}$-factorial modification of $X$, and $X^\prime \to Y$ be a $K_{X^\prime}$-negative divisorial contraction or Mori fiber space. Let $\Delta^\prime$ be the strict transform of $\Delta$ in $X^\prime$. 

Since we are assuming Theorem \ref{Thm_C}$_{d,n}$ and  Theorem \ref{Thm main bounded}$_{d^\prime}$,
by Lemma \ref{Lem bdd of base}, the set of such bases $Y$ is bounded. In particular, there exists some $v_0$ such that any $K_{X^\prime}$-negative divisorial contraction or Mori fiber space of some SQM $X^\prime$ of $X$ is $v_0$-marked. 

Let $\mathcal{S}_{v,(X,\Delta)}$ be the set of $v$-marked $K_{X^\prime}$-negative divisorial contractions or Mori fiber spaces $(X^\prime,\Delta^\prime) \to (Y,A)$ of some SQM $X^\prime$ of $X$. Let $\widetilde{\mathcal{S}}_{v,(X,\Delta)}$ be the set of polarized  contractions $(X^\prime,\Delta^\prime) \to (Y,A)$ such that the equivalence class lies in $\mathcal{S}_{v,(X,\Delta)}$. 

By Theorem \ref{Thm bdd of fano type}, the set $\widetilde{\mathcal{S}}_{v,(X,\Delta)}$ is relatively log bounded. 


By \cite[Proposition 2.10]{BDCS20}, we have a stronger version of boundedness. More precisely, there exists a quasi-projective pair $(\mathcal{X},\mathcal{D})$ and projective morphisms
$g: \mathcal{X} \to (\mathcal{Y},\mathcal{A})$, $h: (\mathcal{Y},\mathcal{A}) \to \mathcal{S}$ where $\mathcal{D}$ does not contain
any fiber of $h\circ g$, such that for every $(X^\prime,\Delta^\prime) \to (Y,A)$ as above, there is a closed point $s \in S$ and an isomorphism
\[\begin{tikzcd}
	{(\mathcal{X}_s,\mathcal{D}_s)} & {(X^\prime,\Delta^\prime)} \\
	{(\mathcal{Y}_s,\mathcal{A}_s)} & {(Y,A)}
	\arrow["\simeq", from=1-1, to=1-2]
	\arrow[from=1-1, to=2-1]
	\arrow[from=1-2, to=2-2]
	\arrow["\simeq", from=2-1, to=2-2]
\end{tikzcd}\]

By Theorem \ref{Thm extraction of strict Calabi-Yau pairs},  there exists a finite type morphism $f: \mathcal{T} \to \mathcal{S}$ such that $(\mathcal{X}_\mathcal{T},\mathcal{D}_\mathcal{T})$ splits as products, i.e. there exists a decomposition $\mathcal{T}  = \sqcup_i \mathcal{T}_i$ into connected components and isomorphisms $(\mathcal{X}_{\mathcal{T}_i},\mathcal{D}_{\mathcal{T}_i}) \simeq {\mathcal{T}_i} \times_{\mathbb{C}}(X^\prime,\Delta^\prime)$, where $(X^\prime,\Delta^\prime)$ is isomorphic in codimension $1$ with $(X,\Delta)$. 
Moreover, the image of $f$ contains all closed points $s\in \mathcal{S}$ such that $(\mathcal{X}_s,\mathcal{D}_s)$ is isomorphic in codimension $1$ with $(X,\Delta)$. 

Now we may argue as \cite[Theorem 5.2]{Xu25}. For each $i$, we have \[\begin{tikzcd}
	{(\mathcal{X}_{\mathcal{T}_i},\mathcal{D}_{\mathcal{T}_i})} & {(X^\prime,\Delta^\prime)\times \mathcal{T}_i} \\
	{(\mathcal{Y}_{\mathcal{T}_i},\mathcal{A}_{\mathcal{T}_i})} \\
	{\mathcal{T}_i} & {\mathcal{T}_i}
	\arrow["\simeq", from=1-1, to=1-2]
	\arrow[from=1-1, to=2-1]
	\arrow[from=1-2, to=3-2]
	\arrow[from=2-1, to=3-1]
	\arrow[from=3-1, to=3-2]
\end{tikzcd}\]
for some $(X^\prime,\Delta^\prime)$, where $X^\prime$ is a small $\mathbb{Q}$-factorial modification of $X$, $\Delta^\prime$ is the strict transform of $\Delta$ on $X^\prime$, and $X^\prime \to Y$ is a $K_{X^\prime}$-negative divisorial contraction or Mori fiber space. 

Let $\mathcal{H}$ be the pullback of $\mathcal{A}_{\mathcal{T}_i}$ to $\mathcal{X}_{\mathcal{T}_i}$. Then for closed points $t_1,t_2 \in \mathcal{T}_i$, the divisors ${ {\mathcal{H}}}_{t_1}$ and ${ {\mathcal{H}}}_{t_2}$, viewed as divisors on $X^\prime$, are algebraically equivalent. 

In particular, we may fill the commutative diagram 
\[\begin{tikzcd}
	{(\mathcal{X}_{\mathcal{T}_i},\mathcal{D}_{\mathcal{T}_i})} & {(X^\prime,\Delta^\prime)\times \mathcal{T}_i} \\
	{\mathcal{Y}_{\mathcal{T}_i}} & {Y\times\mathcal{T}_i} \\
	{\mathcal{T}_i} & {\mathcal{T}_i}
	\arrow["\simeq", from=1-1, to=1-2]
	\arrow[from=1-1, to=2-1]
	\arrow[from=1-2, to=2-2]
	\arrow["\simeq", from=2-1, to=2-2]
	\arrow[from=2-1, to=3-1]
	\arrow[from=2-2, to=3-2]
	\arrow[from=3-1, to=3-2]
\end{tikzcd}\]

Then by definition, each connected component of $\mathcal{T}$ gives only one $v$-marked contraction, so we deduce that $\mathcal{S}_{v,(X,\Delta)}$ is a finite set. 

\hfill
\qedsymbol
\end{Pf}

\section{Proof of Theorem \ref{Thm main cone} and Theorem \ref{Thm main bounded}}

\begin{Lem}\label{Lem4}
Theorem \ref{Thm_B}$_{d,n}$, $n\in \mathbb{N}_{>0}$ implies Theorem \ref{Thm main cone}$_{d}$. 
\end{Lem}

\begin{Pf}
Let $(X,\Delta)$ be a rationally connected $\mathbb{Q}$-factorial klt Calabi-Yau pair of dimension $d$. If $\Delta\neq 0$, by Theorem \ref{Thm_B}$_{d,\rho(X)}$, the movable cone conjecture holds for $(X,\Delta)$. 

If $\Delta = 0$, since $X$ is rationally connected, $X$ is not canonical. In particular, we may extract some divisor $E$ with log discrepancy less than $1$. 
Let $(Y,\Delta_Y)$ be a $\mathbb{Q}$-factorial model that extract $E$ from $(X,\Delta)$ by \cite[Corollary 1.4.3]{BCHM}. 

By Assumption \ref{Ass main} and  \cite[Theorem 1.3]{Xu24}, the movable cone conjecture holds for $(X,\Delta)$ if and only if the movable cone conjecture holds for $(Y,\Delta_Y)$. 

By Theorem \ref{Thm_B}$_{d,\rho(Y)}$ again, the movable cone conjecture holds for $(Y,\Delta_Y)$. 

So Theorem \ref{Thm main cone}$_{d}$ holds. 

\hfill
\qedsymbol
\end{Pf}

\begin{Lem}\label{Lem5}
Theorem \ref{Thm_C}$_{d,n}$, $n\in \mathbb{N}_{>0}$ and Theorem \ref{Thm main cone}$_{d}$ imply Theorem \ref{Thm main bounded}$_{d}$. 
\end{Lem}

\begin{Pf}
let $W$ be the set of klt pairs $(X,B)$ such that $X$ is rationally connected of dimension $d$, $N(K_X+B) \sim 0$. 

When $B = 0$, the required boundedness follows from Assumption \ref{Ass main}, Theorem \ref{Thm main cone}$_{d}$ and \cite[Theorem 1.11]{CLLZ25}. 

When $B\neq 0$, since $W$ is known to be bounded in codimension one, varieties $X$ in $W$ has bounded Picard number, say $\rho(X)\leq n_W$. Then the required log boundedness follows from Theorem \ref{Thm_C}$_{d,n_W}$. 

\hfill
\qedsymbol
\end{Pf}

\section{Proof of Corollary \ref{Cor nonvanishing}}

\begin{Pf}(of Corollary \ref{Cor nonvanishing})

Let $\Pi \subset \mathcal{A}^e(X)$ be its rational polyhedral
fundamental domain under the action of ${\rm Aut}(X,\Delta)$. With $C = \mathcal{A}(X)$ and
$C_+ = {\rm Cone}( \bar{\mathcal{A}}(X)\cap N^1(X)_{\mathbb{Q}})$,
one has $\Pi \subset C_+$ and ${\rm Aut}(X,\Delta) \Pi \supset C$. Then \cite[Proposition-Definition 4.1]{Loo14} gives ${\rm Aut}(X,\Delta) \Pi = C_+$. Thus
every rational nef divisor is numerically equivalent to an effective divisor. 

For any nef effective divisor $D$ on $X$, there exists some $\epsilon>0$ such that $(X,\Delta+\epsilon D)$ is klt. By Assumption \ref{Ass main}, $D$ is semiample. 

\hfill
\qedsymbol
    
\end{Pf}

\bibliographystyle{amsalpha}
\bibliography{refs}

\vspace{1em}
 

\noindent\small{\textsc{Qiuzhen College, Tsinghua University, Beijing, China} }

\noindent\small{Email: \texttt{xufl23@mails.tsinghua.edu.cn}}

\end{document}